\documentclass{article}
\usepackage[english]{babel}
\usepackage[a4paper,top=2cm,bottom=2cm,left=3cm,right=3cm,marginparwidth=1.75cm]{geometry}
\usepackage{amsmath, amsthm, amsfonts, amssymb, amscd}
\usepackage{mathrsfs}
\usepackage{graphicx}
\usepackage{color}
\usepackage[colorlinks=true,hypertexnames=false,linkcolor=blue,citecolor=blue, backref=page]{hyperref}
\usepackage{tikz,pgfplots}
\usetikzlibrary{arrows}
\usepackage{newclude}
\usepackage{setspace}
\usepackage{enumitem}
\usepackage{latexsym}
\usepackage{verbatim}
\usepackage{cite}
\usepackage[noblocks]{authblk}
\usepackage[utf8]{inputenc}

\pdfoutput=1
\advance \textheight by \topskip
\newtheorem*{teo*}{Theorem}

\usepackage{fancyhdr}

\def\ackname{Acknowledgements}%
\newenvironment{ack}[1][\ackname]%
{\ifx#1\empty\else\subsection*{#1.}\fi\par}
{\par}
\usepackage{cancel}
\usepackage[normalem]{ulem}
\newcommand\redst{\bgroup\markoverwith{\textcolor{red}{\rule[0.5ex]{2pt}{0.7pt}}}\ULon}
\newcommand\bluest{\bgroup\markoverwith{\textcolor{blue}{\rule[0.5ex]{2pt}{0.7pt}}}\ULon}

\usepackage[textwidth=2.7cm, color=red!20]{todonotes}
\newcounter{nota}[section]

\usepackage{xparse}
\NewDocumentCommand{\hess}{om}{%
\IfNoValueTF{#1}
{{\rm Hess} (#2)} {{\rm Hess} (#2) \Big\lvert _{#1}} 
}
\usepackage{yhmath}
\usepackage{mathtools}

\newcommand{\ordem}{ o }

\newcommand{\minus}{\scalebox{0.6}[1.0]{$-$}}
\newcommand\restric[2]{ {
	\left.\kern-\nulldelimiterspace 
	#1 
	\vphantom{\big|} 
	\right|_{#2}
	}}
\makeatletter
\let\@fnsymbol\@arabic
\makeatother

\title{Non integrable circular billiards}
\author{S. Oliffson Kamphorst\thanks{Departamento de Matem\'atica, UFMG, Brasil},
S. Pinto-de-Carvalho$^1$
and C. H. Vieira Morais\thanks{Departamento de Matem\'atica, UFES, Brasil}
}
\date{}
\begin{document}
\maketitle

\begin{abstract}

A planar convex billiard is totally integrable if and only if its boundary is a circle \cite{bialy1993convex,wojtkowski1994two,desimoi2026}. This is also true on constant curvature surfaces \cite{bialy2013hopf} when considering geodesic circles.
Using the radial Melnikov potential to define a perturbation of the circular boundary, R. Ramírez-Ros  \cite{ramirez2006break} showed how to break up any given invariant curve of periodic orbits and consequently destroy integrability.
In this work, we use this idea  in a more general context: by perturbing the Euclidean metric inside the unit disk, we manage to destroy invariant curves to obtain non integrable billiards in a broader class of geodesic circles,
shedding light on the question of the integrability of convex billiards on general Riemannian surfaces. Offering a new perspective on this problem, we hope that our result contributes to a better understanding of the relationship between geometry and billiard dynamics.
\end{abstract}
\section{Introduction}
The original billiard problem consists of describing the free motion of a massless particle inside a limited region of the plane,
undergoing elastic reflections at the boundary.  The particle thus moves along polygonal trajectories with constant speed.


The billiard dynamics is conveniently described by a two dimensional conservative map which associates to each impact with the boundary the next one. Each impact is completely specified by the point on the boundary and the direction of motion when leaving it.
The usual variables are the arc length parameter of the boundary and the tangential component of momentum, so the phase space 
of the billiard map is a cylinder.
Convex billiards on the Euclidean plane have been widely studied and we refer to \cite{tabachnikov2005geometry} for a comprehensive review. Among many general results, it is well known that the billiard map is a conservative and uniform twist diffeomorphism with generating function given by the distance between points on the boundary of the region. 


A conservative map  is said to be {\it  integrable} if any orbit stays on an invariant curve of the cylindrical phase space. Alternatively one may characterize integrability by the existence of a non-constant function that is conserved along orbits. A classical example is the elliptical billiard. The reflective property of the ellipse implies the existence of  caustics: any trajectory is tangent to a confocal conic, which is preserved under the map. {
Elliptical caustics are associated to invariant curves which wrap around the cylinder
(rotational type)
and hyperbolic caustics are associated to homotopically trivial invariant curves encircling a period-2 orbit.
A particular case is the circular billiard, where the conservation of angular momentum implies the integrability. By elementary geometry, as any segment connecting two points of the boundary is the base of an isosceles triangle, the reflection angle $\alpha$  is preserved along  any trajectory and so
the phase space is foliated by invariant rotational
horizontal lines as in Figure~\ref{fig:circular}.
\begin{figure}[h]
\begin{center}
\includegraphics[height=3.4truecm]{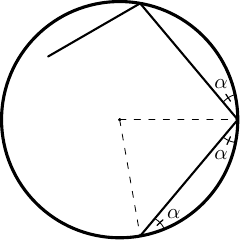}\hskip 1cm
\includegraphics[height=3.4truecm]{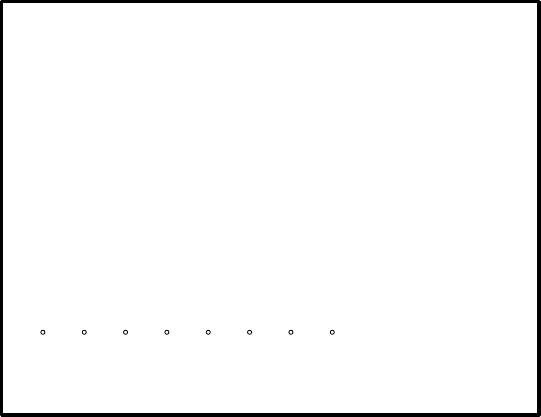}
\end{center}
\caption{Circular billiard: a trajectory and its orbit on the phase space}
\label{fig:circular}
\end{figure}
 It is an example of a {\it totally integrable} map: all the invariant curves  are of the rotational type \cite{bialy1993convex,arnaud2023weak}.
In parallel, the circular billiard table is foliated by a family of concentric circular caustics and periodic trajectories are regular polygons (Figure~\ref{fig:polig}). The invariant curves composed of periodic points are called resonants.
\begin{figure}[h]
\parbox{0.7\hsize}{
\includegraphics[width=3.4truecm]{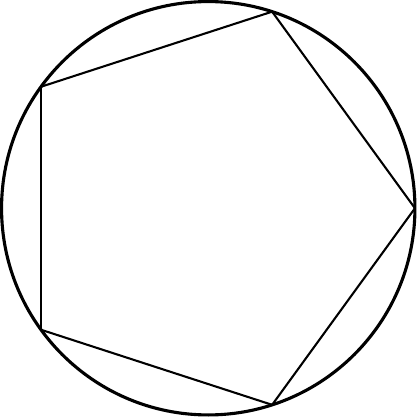}
\includegraphics[width=3.4truecm]{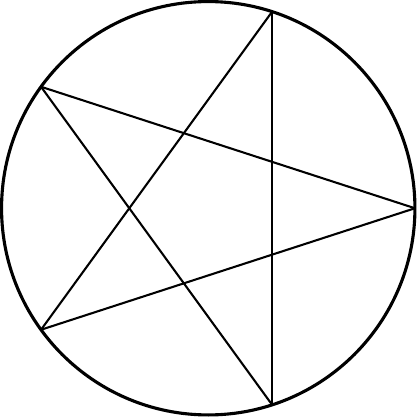}
\includegraphics[width=3.4truecm]{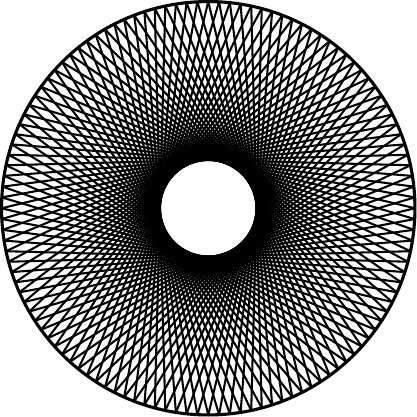}}
\hfill
\parbox{0.27\hsize}{\includegraphics[height=3.4truecm]{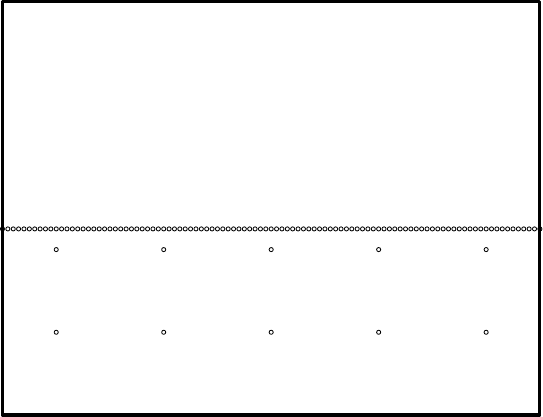}}
\caption{Trajectories and orbits of the circular billiard}
\label{fig:polig}
\end{figure}
We display the phase space of the circular and some elliptical billiards on Figure~\ref{fig:elipses}.
\begin{figure}[h]
\includegraphics[width=0.245\hsize]{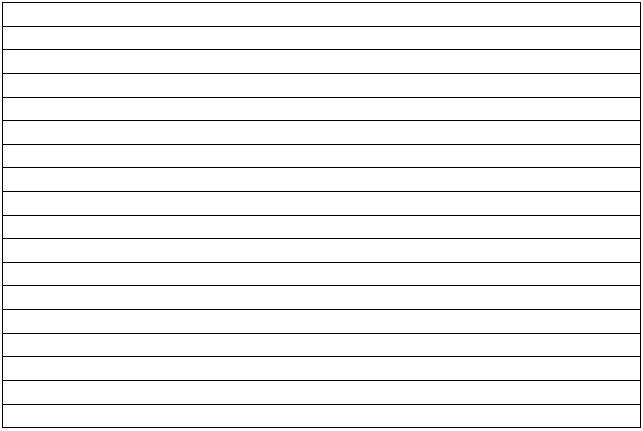}\hfill
\includegraphics[width=0.245\hsize]{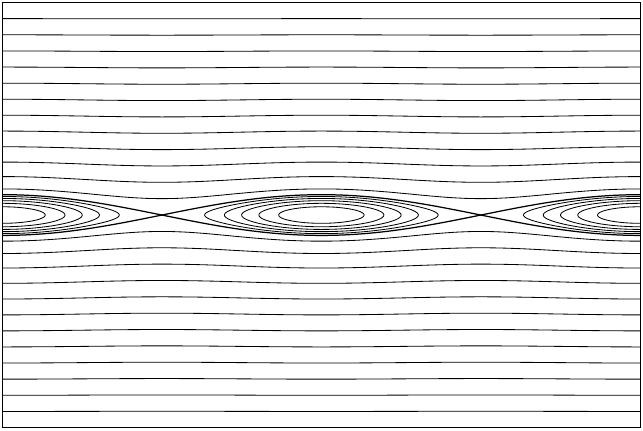}\hfill
\includegraphics[width=0.245\hsize]{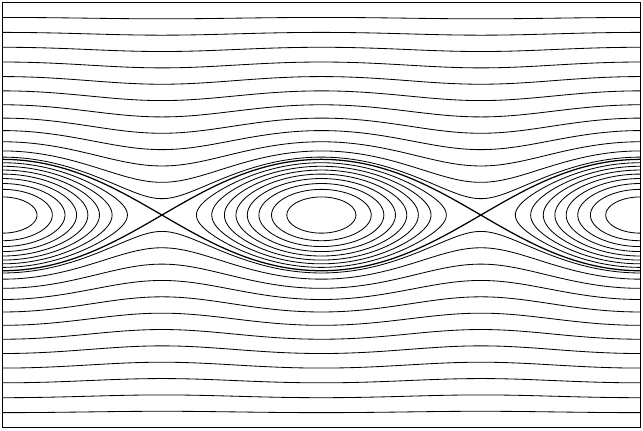}\hfill
\includegraphics[width=0.245\hsize]{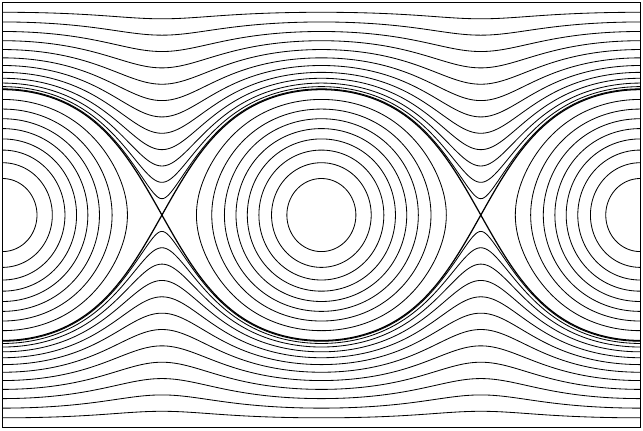}
\caption{The phase space of the circular and some elliptical billiards of different eccentricity.}
\label{fig:elipses}
\end{figure}

Bialy \cite{bialy1993convex} proved a converse result: 
if a convex billiard in the  plane  is totally integrable  then its boundary is a circle.
This also holds in the hyperbolic plane and in the (hemi)sphere  \cite{bialy2013hopf}:
A convex billiard on a constant curvature surface is  totally  integrable if and only its boundary is a (geodesic) circle.
Here, a geodesic circle is understood as the set of points lying at a fixed geodesic distance from a given point on a surface.
Elliptical billiards are also integrable in this context. 
As for the converse, no other convex integrable billiard is known, even in the plane. This is the statement of the famous Birkhoff conjecture dating back to 1927, which has attracted considerable attention and significant progress over the years, including proofs in various particular cases. Recently,  a proof of the conjecture was claimed by OpenIA.
Concerning more general surfaces,  much less is known and even total integrability 
is an open problem. 
In a more general setting, the question emerges whether billiards in geodesic circles are integrable, or whether a totally integrable billiard occurs necessarily in a geodesic circle or even exists.
In this work, we address the first question by investigating  the billiard dynamics in  circle with a more general metric inside it. 
We show that there exist metrics on the plane, where the billiard inside a geodesic circle is not totally integrable. 

With a construction following a standard Melnikov argument,  Ramírez-Ros  \cite{ramirez2006break}
showed how to break up any given resonant invariant curve through a perturbation of the circular boundary, thereby destroying integrability. 
We use a similar argument to obtain a geodesic circle such that the billiard inside it is no longer totally integrable. Our strategy 
consists of modifying the metric inside the unit disk while 
preserving the boundary as a geodesic circle. 
The key point is that, as the generating function is the distance between impacts, all periodic trajectories on a resonant invariant curve must have the same length. In fact, the Melnikov potential in the context of billiards is this length.


To give a naive idea of our construction, let us consider the invariant line associated  to the period three orbits in the planar unitary circle.
All the trajectories are equilateral triangles. We can perturb the flat metric in a small neighborhood  inside the circle  in such a way that it is still a geodesic circle, as in Figure~\ref{fig:circulo}. All the equilateral triangles that do not intersect this neighborhood are then still trajectories of period three. On the other hand, a triangular trajectory intersecting it will have a different perimeter and thus the associated orbit cannot be 3-periodic, implying that the invariant curve is broken. 

In summary, our main result 
states that the Euclidean metric inside a circle can be perturbed so as to destroy any prescribed resonant invariant curve of the billiard map, while still preserving the geodesic distance from each point of the boundary to the center.
This statement is in a certain sense, a counterpart in our context, to the result of Ramírez-Ros \cite{ramirez2006break}. 
However, the direct implication of our construction is that there exist non integrable circular billiards.


\section{Non integrable circles}

\label{sec:exemplo}

We consider {here the unit disk and 
perturb} the Euclidean metric inside it in such a way that its boundary 
remains a {geodesic} circle.
The perturbation can be tunned to break a specific invariant curve of periodic orbits {of the circular billiard dynamics}, using Melnikov potential method.
This approach relies on the fact that the periodic trajectories of  the orbits on invariant curves of rational rotation number are polygons of the same perimeter. Therefore the break-up occurs as the change in the metric causes a change in the length of some trajectories. 
A fully description of the Melnikov method in the context of billiards, is given in  \cite{ramirez2006break, santos2022break}. 
We emphasize that, although it seems natural that small perturbations of the billiard table break invariant curves, in order to obtain a non integrable geodesic circle
we have to do so while maintaining the geodesic distance to the center.

\begin{teo*} \label{mainteo}
For any rational number $\frac{p}{q} \ne \frac{1}{2} \in (0 , 1)$ we can define a metric in the unit disk 
$D = \{(x,y),   x^2+ y^2 \leq 1\} \subset {\mathbb R}^2$
such that its boundary is a geodesic circle and the invariant line of $\frac{p}{q}$ periodic orbits for the associated billiard map in it is broken, resulting in a circular  billiard which is not totally integrable. \end{teo*}

We will give the main ideas of the construction leading to  the above statement, which summarize the result of this work. 
We omit here some technical proofs that will {be} presented in a companion work \cite{geral}, where our construction is extended to geodesic circles on general surfaces. 
For the proofs concerning the Melnikov potential method we refer to \cite{ramirez2006break}. 


Let $D \subset {\mathbb R}^2 $ be the unit disk with center at the origin.
Our first step it to present metrics such that the {unit circle} 
$ \partial D$ is a geodesic circle.
Using polar coordinates, we define a Riemannian metric in ${\mathbb R}^2$ by
\begin{equation}
\label{eqn:metricas}
g_{\varepsilon} (r,\theta) = dr^2 + r^2 (1+ \varepsilon r^2 G(r,\theta)) d\theta^2 = g_0 + \varepsilon {g_1}
\end{equation}
where $G$ is a sufficiently smooth real function of ${\mathbb R}^2$,
and $\varepsilon$ is a small real number.
{ Here $g_0 = dr^2 + r^2 d\theta^2$} denotes the Euclidean metric and 
$g_1 =  r^4 G(r,\theta) {d\theta}^2$ the perturbation. 
With these conditions, the $\varepsilon$-geodesics are close to the the Euclidean straight lines. This implies that $D$ is in a totally normal neighborhood and is geodesically convex \cite{cassiotese,geral}.

Since the coefficients of the metric are $(g_{\varepsilon})_{rr} = 1$ and
$(g_{\varepsilon})_{r\theta} = 0$, the covariant derivative $ \nabla_{\partial r} \partial r$ is null
and so
straight lines through the origin are geodesics. It is then easy to verify directly that the $\varepsilon$-geodesic distance  of any point of $\partial D$ to the origin is $1$.
So, for the metric $g_{\varepsilon}$,  {the boundary $\partial D$} is indeed a geodesic circle  with center at the origin and radius equal to 1.


It is worthwhile to notice that if  the function $G$ does not depend on $\theta$, the billiard map in a geodesic circle around the origin is (totally) integrable \cite{oticos}. 
So, in order to break the integrability, the rotational symmetry has to be broken. 
On the other hand, as long as straight lines through the center are geodesics, the diameters, which by Gauss's Lemma are orthogonal to the boundary, are still two periodic trajectories and the invariant curve of rotation number $\frac{1}{2}$ cannot be destroyed while keeping the circle. In other words, any geodesic circle is necessarily a curve of constant geodesic width.

In what follows, we will argue that the function $G$ can be chosen to produce non integrable circular billiards. 
We assume that it is non negative and has compact support in the interior of the unit disk. As a consequence, $G(1,\theta) =0$ and the metric $g_{\varepsilon}$ coincide with the Euclidean metric $g_0$ along {the boundary}. Moreover, for any $\varepsilon$, 
$\Gamma(s) = (\cos s, \sin s), s \in {\mathbb R}\setminus 2\pi {\mathbb Z} \simeq {\mathbb S}^1$ is a parametrization of $\partial D$ by arc length and so it has constant geodesic curvature $\kappa = 1$.
We denote the geodesic distance by ${\mathbf d}_{\varepsilon}$.

For $G$ fixed, equation~\ref{eqn:metricas} defines a family of metrics  parametrized by $\varepsilon$ which gives rise to a family of circular billiard maps. The billiard maps {are generated}  by the distance functions $H_\varepsilon (s,\hat s) = {\mathbf d}_\varepsilon(\Gamma(s), \Gamma(\hat s))${:
for} each $\varepsilon$ the  map
$T_{\varepsilon}(s,\rho) = (\hat s, \hat \rho) $ is implicitly defined on
$\Omega = \{(s,\rho) \mid   s \in  {\mathbb S}^1 \, , \rho \in  (\minus 1,1) \}$
by 
$$
\rho = - \frac{\partial H_\varepsilon (s,\hat s)}{\partial  s} \quad , \quad
\hat \rho =  \frac{\partial H_\varepsilon (s,\hat s)}{\partial  \hat s} 
$$
Here we take advantage of the common parametrization $\Gamma$ of the boundary $\partial D$ by arc length $s$.
The canonically conjugated variable
$\rho =\cos \alpha$ is the tangential momentum. 
A billiard trajectory moves along a geodesic of $g_{\varepsilon}$ between consecutive impacts with the boundary. At each impact point $\Gamma(s)$, the geodesic is reflected according to the usual billiard reflection law: the angle $\alpha$ between the outgoing geodesic and the tangent $\Gamma'(s)$ is equal to the angle between the incoming geodesic and the tangent. 
{Each $T_{\varepsilon}$ is itself a twist diffeomorphism \cite{morais2024twist}.

For $\varepsilon = 0$ we have the Euclidean circular billiard $T_0$ which is totally integrable: its phase space is foliated by invariant horizontal curves of constant $\rho$.
The rational ones, i.e. with $\alpha =  \frac{p}{q} \pi$ are composed of 
$q$-periodic orbits and the associated trajectories are regular 
$\frac{p}{q}$-polygons. 
The second step in our construction is to choose the support of the function $G$ in order to pinch one of these periodic trajectories to eliminate it and {break up} the corresponding invariant curve. It will be clear from the argument that the choice of the trajectory is arbitrary and also that the construction can be applied to any rational invariant curve with $\frac{p}{q} \ne \frac{1}{2}$, resulting in  non integrable circles for small $\varepsilon \ne 0$.

From now on, let us  fix $\frac{p}{q} \in (0,1)$ and omit the reference to it in our notation.
The corresponding  trajectories for the Euclidean circle are them the regular $\frac{p}{q}$-polygons $P_0(s)$
with vertices at points $\Gamma(s), \Gamma(s_2), \ldots, \Gamma(s_{q})$ with $s_{i} = s + 2\pi (i-1) \, \frac{p}{q}$.  
Let us consider one of these polygons, i.e, let us choose a certain $\tilde s$. 
Now, let $V \in int(D)$  be a {small} neighborhood of a point on one of the sides of the polygon, the straight segment 
$\overline{\Gamma({\tilde s})\Gamma({\tilde s}_2)}$, {and not intersecting the other sides}, as shown on Figure~\ref{fig:circulo} (left) for $\frac{p}{q} = \frac{1}{3}$.
This will be the compact support of the function $G$. 

\begin{figure}[h]
\begin{center}
\includegraphics[height = 4cm]{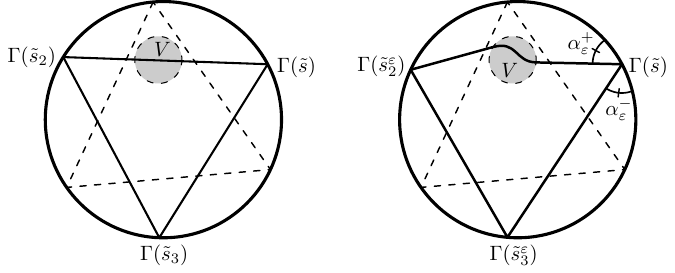}
\end{center}
 \caption{Perturbing the metric inside the circular billiard.}
 \label{fig:circulo}
  \end{figure}


For small $\varepsilon$, the twist property \cite{morais2024twist,ramirez2006break} implies that for each  $s \in {\mathbb S}^1$ there is a direction defined by 
$\rho^+_{\varepsilon}(s) = \cos \alpha^+_{\varepsilon}(s)$ such that 
the billiard trajectory starting at \(\Gamma(s)\) returns to this point after hitting the boundary \(q\) times and winding around it \(p\) times,
i.e.,
$T^q_{\varepsilon}(s,\rho_{\varepsilon}^+(s)) = (s,\rho_{\varepsilon}^-(s))$. 
It is clear that the orbit is periodic  if (and only if) $\rho^+_{\varepsilon} = \rho^-_{\varepsilon} $ as  in Figure~\ref{fig:circulo} (right).
Obviously, this holds  for the $\frac{p}{q}$-regular polygons not intersecting $V$.
Following the variational approach, with the distance as a generating function, this condition is equivalent to the requirement that the perimeter of the periodic trajectories corresponds to critical points of the length function. 
In particular, all the $\frac{p}{q}$-polygons on the invariant line  must have the same perimeter. 
At this point, it should be quite intuitive that, regarding the choice of function $G$, once its support $V$ has been fixed, we have great freedom to adjust it so that the perimeter of the affected polygons is changed and consequently the invariant curve is broken.


To follow more closely the Melnikov argument in \cite{ramirez2006break}, we assume that the generating function is smooth in the variables $(s,\hat s)$ and differentiable with respect to the parameter for $\varepsilon = 0$ \cite{cassiotese,geral}.
The existence of two functions $\rho_{\varepsilon}^+(s)$ and $\rho_{\varepsilon}^-(s)$ such that
 $T^q_{\varepsilon}(s,\rho_{\varepsilon}^+(s))  =  (s,\rho_{\varepsilon}^-(s)) $ is stated and proven in Lemma~4 of
\cite{ramirez2006break} and, 
by Lemma~6 of the same work, they satisfy 
$$
\rho_{\varepsilon}^+(s) - \rho_{\varepsilon}^-(s) = L'_{\varepsilon}(s)
$$
where
$$
 L_{\varepsilon}(s) = \sum_{i=1}^{q} H_{\varepsilon}(s^{\varepsilon}_i,s^{\varepsilon}_{i+1}), \hbox{ with } 
s^{\varepsilon}_1 = s \hbox{ and }
(s^{\varepsilon}_i,\rho_i) = T^{i-1}_{\varepsilon}(s,\rho_{\varepsilon}^+(s)) 
$$
is  the Melnikov potential, which is the perimeter of the $\varepsilon$-geodesic polygon  of vertices   $\{ \Gamma(s), \Gamma(s^{\varepsilon}_2), \ldots \Gamma(s^{\varepsilon}_{q})) \}$ denoted by $P_{\varepsilon}(s^{\epsilon})$. We observe that both the position of the vertices and the length of the sides depend on $\varepsilon$.
It is clear that the $\frac{p}{q}$-invariant curve persists (the orbits are periodic) if and only the function $L_{\varepsilon}$ does not depend on $s$.

We have that 
$$ L_\varepsilon(s) = \int_{P_{\varepsilon}(s^{\varepsilon})} \sqrt{g_{\varepsilon} (\gamma'_\varepsilon,\gamma'_\varepsilon)} \, dt
$$  
where the integral is evaluated along the geodesic polygon $P_{\varepsilon}(s^{\varepsilon})$ and we use $\gamma_{\varepsilon}(t)$ in general to denote the geodesics of $g_{\varepsilon}$. The dependence of the function $L_{\varepsilon}$ on $\varepsilon$, which involves the distance function $H_{\varepsilon}$,  is far from being trivial since besides the geodesics and geodesic distances, the points
of the trajectory 
themselves depend on $\varepsilon$.

It was proved in  \cite{ramirez2006break} that,
writing
$
H_\varepsilon(s, \hat s) = H_0 (s, \hat s) + \varepsilon H_1 (s, \hat s)  + { \ordem(\varepsilon)}
$
the Melnikov potential can be written as
 $$  L_\varepsilon(s) =  L_0 + \varepsilon L_1 (s) + { \ordem (\varepsilon)}$$
where $L_0 = \sum_{i=1}^{q} H_0 (s_i,s_{i+1})$ is the constant perimeter of $P_0 (s)$, the original regular $\frac{p}{q}$-polygon with vertices $\{\Gamma(s), \Gamma(s + 2\pi \frac{p}{q}), \ldots, \Gamma(s - 2\pi \frac{p}{q}) \}$ associated to the orbit  on the  $\frac{p}{q}$-invariant curve in the  Euclidean circular billiard.
Moreover, in the computation of the first order term $L_1$, we can discard the dependence of the points of the trajectory on $\varepsilon$ and
$$
L_1 (s) = \left . \frac{\partial}{\partial\varepsilon} \left(
{ \int_{P_{\varepsilon}(s)}  \sqrt{g_{\varepsilon} (\gamma'_{\varepsilon},\gamma'_{\varepsilon})}} \, dt
\right) \, 
\right \vert_{\varepsilon = 0}
$$
where the integral is taken along the ${\varepsilon}$-geodesic polygon connecting the points of the trajectory corresponding to $s$ in the Euclidean circle $\{ \Gamma(s), \Gamma(s + 2 \pi \frac{p}{q}), \ldots, \Gamma(s - 2\pi \frac{p}{q}) \}$ and not along $P_{\varepsilon}(s^{\varepsilon})$. So we are left to study the variation of the geodesic distance between fixed points as the metric  changes.
Nevertheless, we still have to deal with the dependence of the geodesics and geodesic distances on $\varepsilon$.
This is in fact  a key technical point of our construction \cite{geral}.

A very naive computation obtained by expanding the square root function and taking the limit $\varepsilon \to 0$  yields 
$$
L_1 (s) = \frac{1}{2}
 \int_{P_0 (s)}
{ \frac{ g_1(\gamma'_0,\gamma'_0) }{ \sqrt{g_{0}(\gamma'_0,\gamma'_0) }}} \, dt
$$
where the integral now is evaluated along the regular Euclidean polygon $P_0(s)$ which is the geodesic path for 
$\varepsilon = 0$ and $\gamma_0$ are the straight lines connecting is vertices.
With our definition of the perturbation $g_1$ we have
$$ L_1(s) = \frac{1}{2} \int_{P_0(s)} \theta'(t)^2 r(t)^4 G(r(t),\theta(t)) \, dt$$
and it is clear from the choice of the support of $G$ that $L_1(s) = 0$ for any $s$ which associated $\frac{p}{q}$-trajectory $P_0(s)$ does not  intersect $V$.  
We now choose a function $G$ which is non negative on its support $V$ and not identically zero on 
$V \cap {\overline{{\Gamma(\tilde s)}{\Gamma({\tilde s}+2\pi \frac{p}{q})}}}$. Moreover, as $\frac{p}{q} \ne \frac{1}{2}$ the segment  $ \overline{{\Gamma(\tilde s)}{\Gamma({\tilde s}+2\pi \frac{p}{q})}}$ is not diametrical and so  neither $r(t)$ nor $\theta'(t)$ are zero in $V$. Then
$$ L_1({\tilde s})  = \frac{1}{2} \int_{\Gamma(\tilde s)}^{\Gamma({\tilde s}+2\pi \frac{p}{q})} \theta'(t)^2 r(t)^4 G(r(t),\theta(t)) \, dt > 0$$
We conclude that, for small $\varepsilon$, the $\frac{p}{p}$ rotational invariant curve is broken and so the corresponding circular billiard maps are not totally integrable.


\begin{ack}
{This work originated from the thesis of C.H. Vieira Morais \cite{cassiotese} which was financed by the
Coordenação de Aperfeiçoamento de Pessoal de Nível Superior (CAPES), Brasil.}
We are very grateful to M.J. Dias Carneiro for his interest in this work and for many valuable discussions.
\end{ack}

\bibliographystyle{abbrv}
\bibliography{00-circ-refs}

\end{document}